\documentclass[10pt]{amsart}
\usepackage[T1]{fontenc}
\usepackage[letterpaper,textheight=249mm,vcentering,left=2.5cm,right=2.5cm,headsep=10pt]{geometry}
\usepackage{amsmath,amssymb,amsthm,mathtools}
\usepackage[hidelinks]{hyperref}
\hypersetup{unicode=true,
 pdftitle={The Angular Berwald Quartic and Volume Growth on Landsberg Manifolds},
 pdfauthor={Ming Li and Kefeng Liu},
 pdfsubject={English mathematical manuscript},
 pdfkeywords={Landsberg metric, Berwald curvature, angular quartic, R-quadraticity}}
\allowdisplaybreaks[2]
\newtheorem{theorem}{Theorem}[section]
\newtheorem*{unnumberedcorollary}{Corollary}
\newtheorem{lemma}[theorem]{Lemma}
\newtheorem{corollary}[theorem]{Corollary}
\newtheorem{proposition}[theorem]{Proposition}
\theoremstyle{remark}
\newtheorem{remark}[theorem]{Remark}
\newcommand{\R}{\mathbb R}
\newcommand{\SM}{S_FM}
\newcommand{\HT}{\operatorname{Vol}_{HT}}
\newcommand{\Ric}{\operatorname{Ric}}

\newcommand{\Id}{\operatorname{Id}}
\newcommand{\Iso}{\operatorname{Isom}}

\newcommand{\SO}{\operatorname{SO}}

\newcommand{\dd}{\mathrm d}
\numberwithin{equation}{section}
\title[The Angular Berwald Quartic and Volume Growth on Landsberg Manifolds]%
  {The Angular Berwald Quartic\\and Volume Growth on Landsberg Manifolds}
\author{Ming Li}
\author{Kefeng Liu}
\address{Mathematical Science Research Center, Chongqing University of Technology}
\email[Ming Li]{mingli@cqut.edu.cn}
\email[Kefeng Liu]{kefengliu@cqut.edu.cn}
\date{}
\keywords{Landsberg metric; Berwald curvature; angular quartic; $R$-quadraticity}
\begin{document}
\raggedbottom
\begin{abstract}
Let \(F\) be a forward complete regular Landsberg metric of dimension \(n\ge3\). We prove that \(F\) is Berwald if, along some sequence of radii tending to infinity, the Holmes--Thompson volume of a forward ball about a fixed centre grows sublinearly in its radius. This gives rigidity for finite total volume and, in particular, for closed manifolds. If \(F\) is non-Berwald, we find an end such that, in every neighbourhood of that end, the volume inside a forward ball grows at least linearly with its radius. We also obtain a lower bound for the volume of every sufficiently distant shell in terms of its thickness. For each \(p>0\), the contact integral of \(|c|^p\) over the unit vectors based in such a shell of radii \(r<R\) is bounded below by a positive multiple of \(R^{p+1}-r^{p+1}\), where \(c\) is the trace of the vertical Hessian of \(\log\det(g_{ij})\) with respect to the fundamental tensor. The proof uses the linearity of the curvature fields and a scalar identity along geodesics. In dimensions \(n\ge4\) the linearity argument uses our earlier rank analysis of the angular Berwald quartic. We also give criteria involving geodesic recurrence and, for \(n\ge4\), curvature symmetry and analyticity of a single tangent norm. For \(n\ge3\), the Berwald tensor vanishes at each point where the tangent norm is Euclidean.
\end{abstract}
\maketitle
\section{Introduction and main results}

We study the volume growth of forward complete regular Landsberg metrics in dimension at least three. Our main result, Theorem~\ref{thm:growth}, states that such a metric is Berwald if, for some fixed centre and some sequence of radii tending to infinity, the ratio of the Holmes--Thompson volume of the forward ball to its radius tends to zero. In particular, finite total volume suffices. One can also test volume growth separately on each end. It is enough that each end have a neighbourhood in which the same ratio tends to zero along a sequence of radii chosen for that end.

For a non-Berwald metric, the volume of each sufficiently distant forward shell is bounded below by a positive constant times its thickness. Let \(c\) denote the trace, with respect to the fundamental tensor, of the vertical Hessian of \(\log\det(g_{ij})\). The contact integral of \(|c|^p\) on the unit vectors over each such shell can be bounded from below by \(C_p(R^{p+1}-r^{p+1})\), where \(p>0\) and \(r<R\) are the shell radii. The estimate allows \(R-r\) to tend to zero. On whole balls it yields rigidity if the corresponding integral is \(o(R^{p+1})\) along some sequence. We also give criteria in terms of scalar growth and geodesic recurrence. In dimension at least four we obtain a curvature-symmetry criterion and show that, on a connected base, one real-analytic tangent norm whose square is nonquadratic suffices for Berwaldness.

The proof of Theorem~\ref{thm:growth} begins with the curvature fields. For fixed \(u,v\in T_xM\), let the reference vector \(y\) vary in \(R_x(u,v)(y)\). The orbits of the indicatrix isometry group and the vertical Bianchi identity give linearity in the original tangent coordinates (Section~\ref{sec:linearity}). In dimension at least four, the transitive case uses our rank analysis of the angular Berwald quartic \cite{LL}. Lowering the upper index of the Berwald tensor and restricting to the indicatrix gives this symmetric quartic. If it is nonzero, the indicatrix contains an open set of constant sectional curvature. In dimension three, curvature-field linearity follows from the surface case \cite{LMZ}. In either case the Jacobi endomorphism is quadratic. Crampin's identities then make \(c\) affine along each unit geodesic \cite{Crampin}. By the scalar criterion of Li and Zhang \cite{LZ}, a non-Berwald metric has an open set of initial vectors on which the slope is nonzero. Disjoint time translates of a small subset give the ball-volume bound. Following a connected transverse disc along the same flow gives the shell estimates and identifies an end on which the growth occurs.

\subsection{Results}

Throughout, \(M\) is a connected smooth manifold without boundary. Let \(F\) be smooth and strongly convex on \(TM\setminus0\), positively homogeneous of degree one, with no assumption that \(F(x,-y)=F(x,y)\). Write \(g_{ij}=\frac12(F^2)_{y^iy^j}\), \(G^i\) for the canonical spray, and
\[
 B^i{}_{jkl}=\frac{\partial^3G^i}{\partial y^j\partial y^k\partial y^l}
\]
for its Berwald tensor. We write \(B_x\ne0\) if it is nonzero at some \(y\in T_xM\setminus0\). The metric is Berwald precisely when \(B\) vanishes identically.

Write \(\HT\) for Holmes--Thompson volume and \(B^+(o,r)=\{x\in M:d_F(o,x)<r\}\) for the forward ball.

%The complete-manifold result is the main theorem.

\begin{theorem}[Volume growth on a forward complete manifold]\label{thm:growth}
Let \(F\) be a forward complete regular Landsberg metric of dimension \(n\ge3\). Suppose that for some \(o\in M\),
\[
 \liminf_{r\to\infty}\frac{\HT(B^+(o,r))}{r}=0.
\]
Then \(F\) is Berwald. In particular, the conclusion holds when \(\HT(M)<\infty\). The analogous backward-complete statement holds for backward balls.
\end{theorem}

\begin{unnumberedcorollary}[Mao--Zhou \cite{MZ} in dimension three, Li--Mao--Zhou \cite{LMZ} in higher dimensions]
Let \(M\) be a closed connected manifold of dimension \(n\ge3\). Every regular Landsberg metric on \(M\) is Berwald.
\end{unnumberedcorollary}
\begin{proof}[Deduction from Theorem~\ref{thm:growth}]
On a closed base the unit tangent bundle is compact, so the geodesic flow is complete. Moreover, \(\HT(B^+(o,r))\leq\HT(M)<\infty\) for every \(r>0\). Dividing by \(r\) gives the hypothesis of Theorem~\ref{thm:growth}.
\end{proof}

The linearity in Theorem~\ref{thm:Rquad} lets us regard each curvature field at \(x\) as an endomorphism of \(T_xM\). Let \(\mathfrak h_x\) be the Lie algebra generated by these endomorphisms.

\begin{theorem}[Curvature-symmetry criterion]\label{thm:curv}
For a smooth regular Landsberg metric of dimension \(n\ge4\), let
\[
 U=\left\{x\in M:\dim\mathfrak h_x\ge \binom{n-2}{2}+1\right\}.
\]
Then \(F\) is Berwald on \(U\). In particular, if \(U\) is dense, then \(F\) is Berwald on \(M\). If \(n=4\) and \(B_x\ne0\), the Lie algebra \(\mathfrak h_x\) is either zero or one-dimensional, and in the latter case its generator is a rotation supported on a two-plane.
\end{theorem}

The angular quartic also gives a rigidity criterion involving a single tangent norm.

\begin{theorem}[One analytic tangent norm]\label{thm:analytic}
Suppose \(n\ge4\), \(F\) is a smooth regular Landsberg metric on a connected manifold, and \(F_{x_0}\) is real analytic on \(T_{x_0}M\setminus0\). If \(F_{x_0}^2\) is not quadratic, then \(F\) is Berwald on \(M\).
\end{theorem}

At a Euclidean tangent fibre there is a pointwise conclusion, already in dimension three.

\begin{theorem}[Vanishing at a Euclidean tangent fibre]\label{thm:euclidean-fibre}
Let \(F\) be a smooth regular Landsberg metric on a manifold of dimension \(n\ge3\). If \(F_{x_0}^2\) is a positive-definite quadratic form for some \(x_0\in M\), then \(B(x_0,u)=0\) for every \(0\ne u\in T_{x_0}M\).
\end{theorem}

The proof uses parallel translation along short curves through \(x_0\) and a vanishing lemma for symmetric quartics on its unit sphere. It requires neither completeness nor a curvature assumption on the spray.

Our work on the problem began in dimension two. We obtained a regular non-Berwald Landsberg metric on an open subset of the plane and discussed our approach with J.~Mao before his preprint appeared. We announced the construction at the Conference on Riemann--Finsler Geometry and Related Topics in Chongqing, held on 13--17 November 2026. Our manuscript gives families of such metrics with zero flag curvature \cite{LLS}. Mao's first arXiv version \cite{Mao2}, dated 19 November 2026, does not mention our earlier construction.

\section{The angular Berwald quartic}

Fix \(x\in M\), put \(\Sigma_x=\{y:F(x,y)=1\}\), and let \(h_x\) be the restriction of \(g_y\) to \(T_y\Sigma_x\). Strong convexity and regularity on the entire slit fibre imply that \(\Sigma_x\) is compact and diffeomorphic to \(S^{n-1}\). Let \(C=\frac12D_yg\) be the Cartan cubic, and let \(B_{ijkl}=g_{ia}B^a{}_{jkl}\) be the lowered Berwald tensor.

Write \(E=F_x^2/2\). Differentiating the Landsberg condition \(E_{y^a}B^a{}_{jkl}=0\) gives
\[
 B_{ijkl}=-E_{y^a}\,\partial_{y^i}\partial_{y^j}\partial_{y^k}\partial_{y^l}G^a.
\]
Thus \(B\) is completely symmetric. Since \(G^a\) is homogeneous of degree two, Euler's identity gives zero on radial insertions. Restriction to angular vectors and homogeneity therefore determine \(B\) on the full slit fibre. On the indicatrix it satisfies the twisted Codazzi identity \cite[Lemma~10.1]{LL}
\begin{align}
(\nabla_XB)(Y,Z,U,W)-(\nabla_YB)(X,Z,U,W)
 &=B(X,C_YZ,U,W)-B(Y,C_XZ,U,W), \label{eq:twisted}
\end{align}
where \(C_XY\) is defined by \(h(C_XY,Z)=C(X,Y,Z)\). The Gauss equation of the indicatrix is
\begin{equation}\label{eq:gauss}
 R^h(X,Y)=R_0(X,Y)-[C_X,C_Y],\qquad
 R_0(X,Y)Z=h(Y,Z)X-h(X,Z)Y.
\end{equation}

Here the compatibility identity follows by permuting the last three slots of \eqref{eq:twisted}. With \(h(B_{uz}v,w)=B(u,z,v,w)\) it can be written as
\[
 [C_x,B_{uz}]=[C_u,B_{xz}].
\]
Lower-case \(x,u,z\) in this identity denote angular vectors at the same point of the indicatrix.

\begin{lemma}[A patch of constant sectional curvature]\label{lem:isotropic}
Suppose \(n\ge4\) and \(\Sigma_x\) carries a nonzero smooth symmetric quartic \(B\) satisfying \eqref{eq:twisted}. Then there are a nonempty connected open set \(V\subset\Sigma_x\) and a number \(\kappa\) such that
\[
 R^h=\kappa R_0 \quad\text{on }V.
\]
\end{lemma}

Lemma~\ref{lem:isotropic} is the smooth part of our angular rigidity argument. It follows from the rank analysis in \cite[Corollary~5.53 and Theorems~6.7 and~7.17]{LL}, the Gauss equation \eqref{eq:gauss}, and Schur's lemma on the \((n-1)\)-dimensional indicatrix. In Theorem~\ref{thm:Rquad} we use the resulting open set in dimension at least four when the isometry group acts transitively.

\begin{remark}
The algebraic compatibility identity is a consequence of the fact that \(B\) is the third vertical derivative of the canonical spray, together with the Landsberg condition. It is not an extra assumption for an actual Landsberg metric.
\end{remark}

\section{Linearity of the curvature fields}\label{sec:linearity}

A Finsler metric is \(R\)-quadratic if its Jacobi endomorphism is quadratic in \(y\). Equivalently, its vertical curvature fields are linear in the reference vector. 

\begin{theorem}[Curvature-field linearity]\label{thm:Rquad}
Every smooth regular Landsberg metric of dimension \(n\ge3\) is \(R\)-quadratic on every tangent space.
\end{theorem}

\begin{proof}
For \(n=3\) we use the fibrewise argument of Li, Mao and Zhou \cite[Appendix~B, p.~28]{LMZ}. In the nontransitive case their Lemma~5.2 gives linearity of the curvature fields. In the transitive case the indicatrix is a homogeneous surface, so its Gaussian curvature is constant. Their Lemma~6.4 gives curvature one, and their Theorem~7.1 gives linearity in the original tangent coordinates. These arguments apply on each fibre.

Now let \(n\ge4\). Let \(K_x=\Iso_0(\Sigma_x,h_x)\) be the identity component of the isometry group. Landsberg parallel translation along a path is an isometry between the indicatrices at its endpoints and conjugates their isometry groups. Since \(M\) is connected, transitivity on one indicatrix implies transitivity on every indicatrix.

For \(u,v\in T_xM\), hold \(u\) and \(v\) fixed and let \(y\) vary in \(T_xM\setminus0\). The curvature field \(y\mapsto R_x(u,v)(y)\) is smooth, positively homogeneous of degree one and tangent to the level sets of \(F_x\). It is a Killing field for the fibre Hessian metric, and its dependence on \(u,v\) is alternating and bilinear. If the action of \(K_x\) is nontransitive, \cite[Theorem~5.1]{LMZ} gives linearity in \(y\) in the original tangent coordinates.

Suppose now that the action is transitive. If \(B\equiv0\), the spray comes from an affine connection and its curvature fields are linear. Otherwise, choose \(x_*\) with \(B_{x_*}\ne0\). Lemma~\ref{lem:isotropic} gives a nonempty open subset of \(\Sigma_{x_*}\) on which \(R^h=\kappa R_0\). Transitivity extends this identity to all of \(\Sigma_{x_*}\), and \cite[Proposition~2.20]{LL} gives \(\kappa=1\). Parallel translation therefore identifies every indicatrix isometrically with this round one.

On each fibre the curvature fields satisfy the vertical Bianchi identity
\[
 D_wR_x(u,v)+D_uR_x(v,w)+D_vR_x(w,u)=0,
\]
where \(D_w\) denotes differentiation in the fibre direction \(w\). The round-indicatrix theorem now gives linearity of \(R_x(u,v)\) in the original tangent coordinates \cite[Theorem~7.1]{LMZ}.

In every case the Jacobi endomorphism is quadratic in \(y\). The coefficients \(A^i{}_{jk\ell}(x)=\partial_{y^\ell}R^i{}_{jk}(x,y)\) are independent of \(y\). Evaluating them along a smooth local nonzero section shows that they depend smoothly on \(x\).
\end{proof}

\section{The geodesic scalar identity}\label{sec:scalar}

Let \(\SM=\{(x,y):F(x,y)=1\}\), write \(\pi:\SM\to M\) for the projection, and let \(X\) and \(\phi_t\) be the unit geodesic vector field and its flow. We use Crampin's unhalved convention
\[
 E_{ij}=B^k{}_{kij},\qquad
 \varepsilon=g^{ij}E_{ij},\qquad
 c=g^{ij}\frac{\partial^2}{\partial y^i\partial y^j}\log\det(g_{ab}).
\]
The function \(c\) is a scalar on \(TM\setminus0\): a change of base coordinates adds to \(\log\det g\) a function of \(x\) alone, which disappears after vertical differentiation. Crampin's identities for an \(R\)-quadratic Landsberg metric are
\begin{equation}\label{eq:crampin}
 X\varepsilon=0,\qquad Xc=-2\varepsilon. 
\end{equation}
For the second identity, if \(J_i=\partial_{y^i}\log\det g\), the Landsberg equations give \(\nabla_0J_i=0\) and \(J_{i|j}=2E_{ij}\). Commuting the geodesic derivative with a vertical derivative gives
\(\nabla_0(\partial_{y^j}J_i)=-J_{i|j}\). Taking the \(g\)-trace yields \(Xc=-2\varepsilon\). The first identity follows from \(\nabla_0B=0\), which holds in the \(R\)-quadratic Landsberg case \cite[\S\S2.2--2.3]{Crampin}.

Integrating along the maximal unit geodesic with initial vector \(v\), we obtain
\begin{equation}\label{eq:orbit}
 \varepsilon(\phi_t v)=\varepsilon(v),\qquad c(\phi_t v)=c(v)-2t\varepsilon(v).
\end{equation}
Li and Zhang \cite[Theorem~2, p.~1144]{LZ} proved that a Landsberg metric with identically vanishing Berwald scalar curvature has \(B\equiv0\). See also Crampin \cite[Theorem~3]{Crampin}. On \(\SM\), the scalar \(e\) of Li and Zhang agrees with \(\varepsilon\). By homogeneity it suffices to check vanishing on \(\SM\).

\begin{corollary}[Compact support]\label{cor:support}
If a regular Landsberg metric \(F\) of dimension \(n\ge3\) is Berwald outside a compact subset of \(M\), then \(F\) is Berwald everywhere, even if \(M\) is incomplete.
\end{corollary}
\begin{proof}
If \(F\) is non-Berwald, the scalar criterion gives a unit vector \(v\) with \(\varepsilon(v)\ne0\). By \eqref{eq:orbit}, \(\varepsilon\) has this same value along the lifted geodesic. Since \(\varepsilon\) vanishes over the complement of the given compact set, the geodesic stays in that set throughout its maximal interval. Its lift lies in a compact subset of \(\SM\) and hence extends for all time. There \(c\) is bounded, contradicting the nonzero slope \(-2\varepsilon(v)\) in \eqref{eq:orbit}.
\end{proof}

In fact a geodesic with \(\varepsilon(v)\ne0\) eventually leaves every compact subset of \(M\) at each end of its maximal interval. At an infinite end this follows from \eqref{eq:orbit}. At a finite end, returns to a compact set would give a subsequence of unit velocities converging over that set, and local existence at the limit would continue the geodesic past the endpoint.

\section{Complete bases, volume growth and recurrence}\label{sec:complete}

In this section \(F\) is a forward complete regular Landsberg metric of dimension \(n\ge3\). Its unit geodesic flow is defined for all \(t\ge0\), and Theorem~\ref{thm:Rquad} gives the scalar identities \eqref{eq:crampin}.

Let \(\alpha=F_{y^i}\dd x^i\) be the Hilbert form on \(\SM\), and let \(\omega_n\) be the volume of the Euclidean unit ball. The unit geodesic flow is the Reeb flow of \(\alpha\). It preserves the form \(\Omega\) and the measure \(\mu\) given by
\begin{equation}\label{eq:measure}
 \Omega=\frac{\alpha\wedge(\dd\alpha)^{n-1}}{n!\,\omega_n},
 \qquad \dd\mu=|\Omega|,\qquad \mu(\pi^{-1}A)=\HT(A).
\end{equation}
For the last equality, the Legendre map identifies \(\alpha\) with the restriction of the tautological form on the unit cosphere bundle. Radial integration of the symplectic volume over the unit codisc bundle above \(A\), followed by division by \(\omega_n\), gives precisely \(\mu(\pi^{-1}A)\).

\begin{proof}[Proof of Theorem~\ref{thm:growth}]
Suppose \(F\) is non-Berwald. There is a nonempty open set \(D=\{v\in\SM:\varepsilon(v)\ne0\}\). On \(D\) put \(s=-c/(2\varepsilon)\). It follows from \eqref{eq:orbit} that
\begin{equation}\label{eq:time}
 s(\phi_t v)=s(v)+t \qquad (v\in D,\ t\ge0).
\end{equation}
Take a nonempty relatively compact open set \(V\subset D\) whose \(s\)-values lie in an interval of length less than one. Then \(V,\phi_1V,\ldots,\phi_{N-1}V\) are disjoint and have the same positive measure. Choose \(r_0>\sup_{v\in V}d_F(o,\pi v)\). Unit speed and the forward triangle inequality put all \(N\) images in \(\pi^{-1}B^+(o,r_0+N)\). Thus
\[
 \HT(B^+(o,r_0+N))\ge N\mu(V).
\]
For \(R>r_0+1\) take \(N=\lfloor R-r_0\rfloor\). We obtain \(\liminf_{R\to\infty}\HT(B^+(o,R))/R\ge\mu(V)>0\), contrary to the hypothesis. Finite total volume implies the required limit condition. For the backward assertion apply the forward result to the reverse metric \(\overleftarrow F(x,y)=F(x,-y)\). Its forward balls are the backward balls of \(F\), and fibre reflection preserves the Holmes--Thompson density.
\end{proof}

\subsection{The volume of a shell}
Counting integer-time images gives a lower bound for the whole ball. For a shell we use the same function \(s\) to choose a transverse section and follow all its geodesics through the prescribed range of distances.

\begin{theorem}[Shell-volume estimate]\label{thm:shell}
Let \(F\) be a forward complete regular Landsberg metric of dimension \(n\ge3\). If \(F\) is non-Berwald, then for each \(o\in M\) there are \(a>0\) and \(r_0>0\) such that for every \(R>r\ge r_0\),
\begin{equation}\label{eq:shell}
 \HT(H_o(r,R))\ge a(R-r),\qquad H_o(r,R)=\{x:r<d_F(o,x)<R\}.
\end{equation}
In particular, \(F\) is Berwald if for some \(o\) there are radii \(R_j>r_j\to\infty\) such that
\[
 \lim_{j\to\infty}\frac{\HT(H_o(r_j,R_j))}{R_j-r_j}=0 .
\]
\end{theorem}
\begin{proof}
Use the function \(s\) on \(D\) from \eqref{eq:time}. Since \(Xs=1\), a level of \(s\) contains a compact coordinate disc \(P\) of codimension one in \(\SM\), with nonempty relative interior. Define \(\Phi(w,t)=\phi_t w\) for \(w\in P\) and \(t\ge0\). If two images agree, \eqref{eq:time} gives equality of the times and uniqueness of the flow then gives equality of the initial vectors. The transverse density \(\dd\nu=\bigl|\left.(\iota_X\Omega)\right|_{TP}\bigr|\) has \(0<\nu(P)<\infty\). Since \(\Phi_*\partial_t=X\) and the flow preserves \(\Omega\), the pullback of \(\dd\mu\) by \(\Phi\) is \(\dd\nu\,\dd t\).

For each \(w\in P\) put \(r_w(t)=d_F(o,\pi\phi_t w)\). Equation~\eqref{eq:orbit} gives \(|c(\phi_t w)|\to\infty\). By the forward Hopf--Rinow theorem the closed forward balls are compact \cite[\S6.6]{BCS}. As \(c\) is bounded over each of them, \(r_w(t)\to\infty\). Choose \(r_0>\max_{w\in P}r_w(0)\). For \(R>r\ge r_0\), let \(t_R\) be the first time \(r_w(t)=R\), and \(t_r\) the last time before \(t_R\) at which \(r_w(t)=r\). Continuity gives \(r<r_w(t)<R\) throughout \((t_r,t_R)\). The forward triangle inequality along this unit-speed segment gives \(R-r\le t_R-t_r\).

Put \(H=H_o(r,R)\). Using injectivity of \(\Phi\) on finite time intervals and then monotone convergence, we obtain
\[
 \HT(H)=\mu(\pi^{-1}H)
 \ \ge\ \int_P\int_0^\infty \mathbf{1}_H(\pi\phi_t w)\,\dd t\,\dd\nu(w)
 \ \ge\ \nu(P)(R-r).
\]
Thus \eqref{eq:shell} holds with \(a=\nu(P)\), independently of the two radii. Distinct projected geodesics may intersect in \(H\), since the integration takes place in \(\SM\).
\end{proof}

Fixing the inner radius in \eqref{eq:shell} recovers the ball estimate used in Theorem~\ref{thm:growth}. The shell condition also applies to metrics of linear ball-volume growth. On \(\mathbb R^n\) take the rotationally symmetric Riemannian metric \(\dd r^2+f(r)^2g_{S^{n-1}}\), with \(f(r)=r\) near zero. Arrange \(f=1/j\) on \([2^j,2^j+1]\) for \(j\ge3\), interpolate smoothly to \(1\) on the unit intervals on either side, and set \(f=1\) elsewhere for large \(r\). Choose the interpolations with \(1/j\le f\le1\). The distance from the origin is \(r\), so closed metric balls are compact. If \(\sigma_{n-1}\) denotes the area of the Euclidean unit sphere, the Riemannian volume density in the radial integral is \(\sigma_{n-1}f^{n-1}\). The intervals on which \(f\ne1\) have total length \(O(\log R)\) up to \(R\), giving ball volume \(\sigma_{n-1}R+O(\log R)\). The indicated unit shells have volumes \(\sigma_{n-1}j^{1-n}\to0\).

\subsection{Integral and pointwise growth of the scalar}
We now integrate \(|c|^p\) over the part of the same flow tube that crosses a prescribed shell.

\begin{theorem}[Weighted shell estimate]\label{thm:integral}
Let \(F\) be a forward complete regular Landsberg metric of dimension \(n\ge3\). If \(F\) is non-Berwald, then for each \(p>0\) there is a constant \(C_p>0\) such that, for every centre \(o\in M\) and all \(R>r\ge r_o\),
\begin{equation}\label{eq:weighted-shell}
 \int_{\pi^{-1}H_o(r,R)} |c|^p\,\dd\mu
 \ \ge\ C_p\bigl(R^{p+1}-r^{p+1}\bigr),
\end{equation}
where the threshold \(r_o>0\) may depend on \(o\). In particular, \(F\) is Berwald if for some \(o\) and \(p>0\) the ratio of this integral to \(R^{p+1}-r^{p+1}\) tends to zero along shells with \(r\to\infty\). The same conclusion holds if
\begin{equation}\label{eq:integral-growth}
 \liminf_{R\to\infty}\frac{1}{R^{p+1}}
 \int_{\pi^{-1}B^+(o,R)} |c|^p\,\dd\mu=0 .
\end{equation}
\end{theorem}
\begin{proof}
Fix the transverse disc \(P\) in the proof of Theorem~\ref{thm:shell} independently of \(o\), and write \(s_0\) for the value of \(s\) on \(P\). By \eqref{eq:time}, \(c(\phi_t w)=-2\varepsilon(w)(s_0+t)\) for \(w\in P\). Choose \(d_0>\max_{w\in P}d_F(o,\pi w)\). On the crossing interval \((t_r,t_R)\) of that proof, unit speed gives \(t_r\ge r-d_0\) and \(t_R-t_r\ge R-r\). Thus for \(r<u<R\) the time \(t=t_r+u-r\) lies in the shell crossing and \(s_0+t\ge s_0+u-d_0\). Choose \(r_o>d_0\) so large that the last expression is at least \(u/2\) whenever \(u\ge r_o\). Along each orbit the shell integral in time is therefore bounded below by \(|\varepsilon(w)|^p\int_r^R u^p\,\dd u\). Integration over \(P\) gives \eqref{eq:weighted-shell} with
\[
 C_p=\frac{1}{p+1}\int_P|\varepsilon|^p\,\dd\nu>0 .
\]

For the whole ball, the tube up to time \(R-d_0\) lies over \(B^+(o,R)\). Integrating the exact expression for \(|c(\phi_t w)|^p\) on this interval gives
\[
 \int_{\pi^{-1}B^+(o,R)} |c|^p\,\dd\mu
 \ \ge\ 2^p\int_P|\varepsilon|^p\,\dd\nu\int_0^{R-d_0}|s_0+t|^p\,\dd t
 \qquad(R>d_0).
\]
After division by \(R^{p+1}\), the right-hand side tends to \(2^p C_p\), which proves the criterion \eqref{eq:integral-growth}.
\end{proof}

The same shell estimate holds with \(d_F(o,\cdot)\) replaced by any continuous exhaustion \(\rho\) with compact sublevel sets and \(\rho(y)-\rho(x)\le d_F(x,y)\). Along each projected orbit from \(P\), escape from compact sets gives \(\rho\to\infty\), and the inequality for \(\rho\) gives the two crossing-time bounds used above.

There is also a pointwise growth criterion. Given \(o\in M\), write \(d_o(x)=d_F(o,x)\) and put
\[
 A_o(R)=\sup\{|c(v)|:v\in\SM,\ d_o(\pi v)\le R\}.
\]
Compactness of the closed forward balls shows that \(A_o(R)\) is finite.

\begin{proposition}\label{prop:scalar}
If \(\liminf_{R\to\infty}A_o(R)/R=0\) for some \(o\), then \(F\) is Berwald. The same conclusion holds if \(\liminf_{t\to\infty}|c(\phi_t v)|/t=0\) for every unit vector \(v\).
\end{proposition}
\begin{proof}
Fix \(v\) and put \(d_0=d_o(\pi v)\). Unit speed gives \(d_o(\pi\phi_t v)\le d_0+t\). For \(R>d_0\), take \(t=R-d_0\) in \eqref{eq:orbit}. Then
\[
 A_o(R)\ge |c(v)-2(R-d_0)\varepsilon(v)|,\qquad
 \liminf_{R\to\infty}\frac{A_o(R)}{R}\ge 2|\varepsilon(v)|.
\]
The first hypothesis gives \(\varepsilon=0\) on \(\SM\). For the second, \eqref{eq:orbit} gives \(\lim_{t\to\infty}|c(\phi_t v)|/t=2|\varepsilon(v)|\). The scalar criterion applies in both cases. The special case of bounded \(c\) is \cite[Theorem~5]{Crampin}.
\end{proof}

\subsection{Return of the geodesic flow}
A vector \(v\in\SM\) is forward nonwandering if every neighbourhood \(U\) of \(v\) satisfies \(\phi_tU\cap U\ne\varnothing\) for arbitrarily large \(t\). We call the time-one map conservative for \(\mu\) if every measurable \(E\) with \(0<\mu(E)<\infty\) satisfies \(\mu(E\cap\phi_k^{-1}E)>0\) for some integer \(k\ge1\), where \(\phi_k^{-1}E\) denotes the preimage.

\begin{theorem}\label{thm:return}
The metric \(F\) is Berwald if forward nonwandering vectors are dense in \(\SM\), or if the time-one map is conservative for \(\mu\). It also suffices that for each \(v\) in a dense set of unit vectors there exist a compact set \(K_v\subset M\) and times \(t_j\to\infty\) with \(\pi\phi_{t_j}v\in K_v\).
\end{theorem}
\begin{proof}
On \(D=\{\varepsilon\ne0\}\), the function \(s=-c/(2\varepsilon)\) satisfies \eqref{eq:time}. For any \(v\in D\), take a relatively compact open neighbourhood \(U\subset D\) with \(s(U)\) in an interval of length less than one. Equation~\eqref{eq:time} gives \(\phi_tU\cap U=\varnothing\) for all \(t\ge1\). Thus all forward nonwandering vectors belong to the closed set \(\{\varepsilon=0\}\). Also \(0<\mu(U)<\infty\) and \(U\cap\phi_k^{-1}U=\varnothing\) for every positive integer \(k\). Each of the first two hypotheses therefore forces \(D\) to be empty. Under the last hypothesis, \(c(\phi_{t_j}v)\) stays bounded above in absolute value on \(\pi^{-1}K_v\). Equation~\eqref{eq:orbit} gives \(\varepsilon(v)=0\) for a dense set of \(v\), hence for all \(v\).
\end{proof}
In particular the last condition holds if forward recurrent directions are dense, or if the directions whose projected geodesics have compact closure are dense.

\subsection{Volume growth on an end}
For a compact exhaustion \(K_j\subset\operatorname{int} K_{j+1}\) of a noncompact \(M\), an end \(e\) is represented by nested components \(E_j\) of \(M\setminus K_j\) with noncompact closure. A neighbourhood of \(e\) is an open set containing some \(E_j\).

\begin{proposition}[Volume growth on an end]\label{prop:end}
Let \(F\) be a forward complete regular Landsberg metric of dimension \(n\ge3\) on a noncompact manifold. If \(F\) is non-Berwald, there are an end \(e\) and a constant \(b>0\) such that for every neighbourhood \(E\) of \(e\) and every \(o\in M\),
\[
 \liminf_{R\to\infty}\frac{\HT(E\cap B^+(o,R))}{R}\ge b .
\]
Consequently, \(F\) is Berwald if, for some \(o\), every end has a neighbourhood for which this lower limit is zero. The sequence of radii may depend on the end.
\end{proposition}
\begin{proof}
Take the disc \(P\) in the proof of Theorem~\ref{thm:shell} to be connected and fix \(0<\delta<\min_P|\varepsilon|\). For every \(w\in P\), equation~\eqref{eq:orbit} gives
\[
 |c(\phi_t w)|\ge 2\delta t-\max_P|c|.
\]
Since \(c\) is bounded on \(\pi^{-1}K_j\), we can choose increasing times \(T_j\) such that the projected tube \(\pi\Phi(P\times[T_j,\infty))\) avoids \(K_j\). This tail is connected and escapes every compact set, so it lies in a component \(E_j\) of \(M\setminus K_j\) with noncompact closure. The tails are nested, hence \(E_{j+1}\subset E_j\). They determine an end \(e\).

Given a neighbourhood \(E\) of \(e\), choose \(j\) with \(E_j\subset E\). Take \(d_0>\max_{w\in P}d_F(o,\pi w)\). For \(R>d_0+T_j\), the tube \(\Phi(P\times[T_j,R-d_0])\) lies over \(E\cap B^+(o,R)\). Its contact measure is \(\nu(P)(R-d_0-T_j)\). By \eqref{eq:measure}, division by \(R\) gives the asserted lower bound with \(b=\nu(P)\).
\end{proof}

To see the effect of choosing radii separately on the two ends, give \(\mathbb R\times S^{n-1}\) the Riemannian metric \(\dd t^2+f(t)^2h\), where \(h\) is the unit round metric. For \(r\ge0\) set \(a_\pm(r)=f(\pm r)^{n-1}\). Choose smooth positive \(a_\pm\) with \(a_++a_-=2\), both equal to one near zero. Put \(r_1=4\) and \(r_{j+1}=r_j^2\). On \([r_j+1,r_{j+1}]\), take \(a_+=1/j\) for odd \(j\) and \(a_-=1/j\) for even \(j\), interpolating over the intervening unit intervals. From \(o=(0,\theta_0)\) one has \(|t|\le d(o,(t,\theta))\le |t|+\pi\), by first travelling along the central sphere and then along a meridian. In particular the metric is complete. Write \(\sigma=\operatorname{Vol}_h(S^{n-1})\). The sum \(a_++a_-=2\) and the distance bounds give \(\operatorname{Vol}(B(o,R))=2\sigma R+O(1)\). At \(R=r_{j+1}\), the volume in the half-cylinder whose density is \(1/j\) on that interval is at most \(\sigma(2r_j+2+R/j)=o(R)\). The positive and negative ends thus satisfy the hypothesis of Proposition~\ref{prop:end} along the odd and even subsequences, respectively.

\section{Curvature symmetry on a smooth base}

By Theorem~\ref{thm:Rquad}, write
\[
 R_x(u,v)(y)=A_x(u,v)y.
\]
Each \(A_x(u,v)\) generates linear isometries of \(F_x\), because its vector field is tangent to the indicatrix. The group generated by these one-parameter subgroups is relatively compact. For a smoothly varying invariant inner product \(q_x\), take the dual of
\[
 q_x^*(\alpha,\beta)=
 \frac{\int_{F_x(y)<1}\alpha(y)\beta(y)\,dy}{\int_{F_x(y)<1}dy}.
\]
A change of linear density cancels in the quotient. Radial integration in a coordinate chart gives smoothness in \(x\). Let \(\mathfrak h_x\) be the Lie algebra generated by all \(A_x(u,v)\).

\begin{lemma}[Large symmetry of a norm]\label{lem:symmetry}
Let \(H\subset\SO(V,q)\) be compact and connected, \(\dim V=n\ge4\), and suppose \(H\) preserves a smooth Minkowski norm \(F\). If
\[
 \dim H\ge \binom{n-2}{2}+1,
\]
then, in a \(q\)-orthogonal splitting, \(F\) is invariant under either \(\SO(1)\times\SO(n-1)\) or \(\SO(2)\times\SO(n-2)\).
\end{lemma}

\begin{proof}
Put \(d=n-2\) and restrict \(F\) to the unit sphere of \(q\). If it is constant, \(F\) is Euclidean and has both asserted symmetries. Otherwise choose a regular value between its minimum and maximum. A connected component \(L\) of the level set is a compact hypersurface of dimension \(d\), preserved by \(H\), and its unit normal is \(H\)-equivariant.

If \(L\) is totally umbilic, its scalar shape operator is constant by Codazzi. The vector \(\lambda p+\nu\) is then constant along \(L\), so \(H\) fixes an axis. If its action on the orthogonal unit sphere were not transitive, an averaged nonconstant invariant function would have a regular point whose stabilizer fixes both the point and its gradient. Its orbit dimension is at most \(d-1\) and its stabilizer dimension at most \(\binom{d-1}{2}\). This would give \(\dim H\le \binom d2\), contrary to the hypothesis. Thus \(F\) is invariant under all rotations fixing the axis.

If \(L\) is not totally umbilic, at a point \(p\) the principal curvatures have multiplicities \(e_1,\ldots,e_s\), with \(s\ge2\). The isotropy group fixes \(p,\nu(p)\) and preserves each principal space. Consequently
\[
 \binom d2+1\le\dim H
 \le d+\sum_{i=1}^s\binom{e_i}{2}
 \le d+\binom{d-1}{2}=\binom d2+1.
\]
Equality forces multiplicities \(d-1,1\) and an orbit of dimension \(d\). The orbit is open and closed in \(L\). Thus \(H\) acts transitively on \(L\), and its two principal curvatures \(\lambda,\mu\) are constant.

Here are the needed details of the splitting. Denote the two eigendistributions by \(D_\lambda,D_\mu\) and the induced connection by \(\nabla\). For \(X\in D_\lambda,\ Y\in D_\mu\), the Codazzi equation for the shape operator \(S\) gives
\[
 (\mu\Id-S)\nabla_XY=(\lambda\Id-S)\nabla_YX.
\]
The sides belong to orthogonal principal spaces and hence both vanish. Metric compatibility now shows that the two distributions are parallel in all tangent directions. The mixed sectional curvature of \(L\) is zero. The Gauss equation in the unit sphere gives \(1+\lambda\mu=0\). The subspace
\[
 W_\lambda(p)=D_\lambda(p)\oplus\R(p-\lambda\nu(p))
\]
is constant in \(V\) along \(L\). Indeed, \(D_X(p-\lambda\nu)=(\Id+\lambda S)X\) belongs to \(D_\lambda\). For a section \(Z\) of \(D_\lambda\) the ambient derivative is
\(D_X Z=\nabla_X Z-\langle X,Z\rangle(p-\lambda\nu)\).
The same proof applies to \(W_\mu\). These fixed spaces are orthogonal since \(1+\lambda\mu=0\), and their dimensions are \(d\) and \(2\). The action preserves both spaces. By connectedness \(H\subset\SO(d)\times\SO(2)\), and both groups have dimension \(\binom d2+1\). They coincide, proving the lemma.
\end{proof}

\begin{proof}[Proof of Theorem~\ref{thm:curv}]
The function \(x\mapsto\dim\mathfrak h_x\) is lower semicontinuous, since any finite family of independent iterated brackets of the smooth local generators remains independent nearby. Hence \(U\) is open. On \(U\), the closure of the group generated by \(\exp(tA_x(u,v))\) has dimension at least \(\binom{n-2}{2}+1\), so Lemma~\ref{lem:symmetry} applies.

For \(k=1,2\), let \(U_k\) denote the points of \(U\) at which the corresponding block symmetry occurs. Each \(U_k\) is relatively closed. Let \(x_j\in U_k\) tend to \(x\in U\). In a local \(q\)-orthonormal frame the corresponding \(k\)-planes have a convergent subsequence. Orthogonal maps tending to the identity take the limiting splitting to these splittings. Conjugating each block rotation by these maps and passing to the limit gives the same symmetry for \(F_x\). Since \(U=U_1\cup U_2\), the union of the relative interiors of \(U_1,U_2\) is dense in \(U\). On each such interior the theorem of Xu and Matveev gives \(B=0\) \cite[Corollary 1.10]{XM}. Continuity gives \(B=0\) on \(U\) and on its closure.

If \(n=4\), the threshold is \(2\). Thus at every point with \(B_x\ne0\), the Lie algebra generated by the curvature endomorphisms has dimension at most one. In the one-dimensional case write \(A_x(u,v)=\omega(u,v)J\), where \(\omega\ne0\) is a two-form and \(J\) is skew for \(q_x\). The vertical Bianchi identity reads
\[
 \omega(u,v)Jw+\omega(v,w)Ju+\omega(w,u)Jv=0.
\]
For fixed \(u,v\) with \(\omega(u,v)\ne0\), it follows that \({\rm im}\,J\subset {\rm span}\{Ju,Jv\}\). Since \(J\) is skew and nonzero, its image \(P\) is a two-plane. The group \(\exp(tJ)\) rotates \(P\) and fixes \(P^\perp\) pointwise. The two-form \(\omega\) is also supported on \(P\). In the Bianchi identity take \(w\in P^\perp\) and choose a basis \(u,v\) of \(P\). The independence of \(Ju,Jv\) gives \(\omega(u,w)=\omega(v,w)=0\). Taking two vectors in \(P^\perp\) and a third in \(P\) gives \(\omega|_{P^\perp\times P^\perp}=0\).
\end{proof}

\begin{corollary}
Assume \(n\ge4\). If the Jacobi endomorphism has rank \(n-1\) at one direction over \(x\), then \(F\) is Riemannian on a neighbourhood of \(x\). If this rank condition holds at every point of a dense subset of the base, then \(F\) is Riemannian on \(M\).
\end{corollary}
\begin{proof}
Write \(\rho_{x,y}(v)=R_x(y,v)(y)\) for the Jacobi endomorphism in our curvature convention. At \(p=y/F_x(y)\), the tangent space to the orbit of the compact closure of the linear curvature group contains every \(A_x(y,v)p=\rho_{x,y}(v)/F_x(y)\). Its dimension is \(n-1\), so the orbit is open and closed in the connected indicatrix. Since the group preserves \(q_x\), the indicatrix is a \(q_x\)-sphere centred at zero. Thus \(F_x\) is Euclidean. A nonzero minor of order \(n-1\) persists along a smooth local section through \(y\), so the same conclusion holds throughout a base neighbourhood. If the rank condition holds over a dense subset, the same orbit argument makes each fibre over that subset Euclidean. The Cartan tensor therefore vanishes over those fibres, and continuity gives \(D_y g=0\) on \(TM\setminus0\). Hence \(g\) is independent of \(y\) on each slit fibre and defines a Riemannian metric inducing \(F\).
\end{proof}

\subsection{A rotation on a flat Hessian fibre}
There is a further restriction in the globally round case. Suppose a smooth regular Minkowski norm on \(V\), \(\dim V=n\ge3\), has flat Hessian metric and is invariant under an effective linear circle action rotating a single two-plane and fixing a complementary \((n-2)\)-plane pointwise. Then the norm is Euclidean.

To prove this, use polar coordinates \((r,\theta)\) in the rotating plane and coordinates \(z\) on its complement. Write \(F^2/2=H(r,z)\). On \(r>0\) direct differentiation in Cartesian fibre coordinates gives
\[
 g=b+w^2d\theta^2,\qquad b=D^2_{(r,z)}H,\qquad w^2=rH_r>0.
\]
The cone formula makes the compact simply connected indicatrix a complete manifold of curvature one. An isometry to the unit round sphere therefore extends radially to an isometry to the punctured Euclidean space. It conjugates the circle to a group of orthogonal maps, since it preserves the radial coordinate. Its fixed set has dimension \(n-2\), so the conjugate action rotates a single plane. The original action has minimal period \(2\pi\) away from its fixed set, so the angular speed has absolute value one. The length \(w\) of its generator is thus the Euclidean distance to the fixed plane in the isometric coordinates. In particular \(|dw|_{b^{-1}}^2=1\) on \(r>0\).

Now \(b^{-1}dH_r=\partial_r\). Differentiation of \(w^2=rH_r\) yields
\[
 |dw|_{b^{-1}}^2
 =1+\frac{|H_r\,dr-r\,dH_r|_{b^{-1}}^2}{4rH_r}.
\]
Consequently \(d(H_r/r)=0\). Integration gives \(H=ar^2/2+H_0(z)\) with \(a>0\). The function \(H_0\) is homogeneous of degree two and is smooth at \(z=0\), as one sees on the slice \(r=1\). Taylor expansion to second order at zero and homogeneity give \(H_0(z)=D^2H_0(0)[z,z]/2\). Continuity extends the formula to \(r=0\). Strong convexity makes the resulting quadratic form positive definite.

In dimension four, suppose that one indicatrix is round of curvature one. Landsberg transport then makes every indicatrix round and all fibre Hessian metrics flat. If \(A_x\ne0\) and \(B_x\ne0\) at the same base point, both properties persist on a neighbourhood. Theorem~\ref{thm:curv} supplies a linear simple rotation on every fibre there. The preceding argument makes every such fibre Euclidean, so the metric is Riemannian on the neighbourhood, a contradiction. Hence a four-dimensional example with round indicatrices could have \(B_x\ne0\) only where \(A_x=0\), in fact in the interior of the base locus \(A=0\).

\section{Rigidity from a single tangent fibre}

\subsection{One analytic fibre and smooth propagation}

\begin{proof}[Proof of Theorem~\ref{thm:analytic}]
Suppose \(B_x\ne0\) at some \(x\in M\). By Lemma~\ref{lem:isotropic}, there are a nonempty connected open set \(V\subset\Sigma_x\) and a constant \(\kappa\) such that \(R^{h_x}=\kappa R_0\) on \(V\).

Choose a path from \(x\) to \(x_0\). Conservation of \(F\) keeps the horizontal lift of a unit vector in the compact indicatrix bundle over the parameter interval of the path. The lift therefore continues to the endpoint, and the reverse path gives the inverse. By homogeneity parallel translation exists on the whole slit fibre. The Landsberg condition makes it an isometry for the fibre Hessian metric. It gives an isometry of indicatrices, so the analytic indicatrix at \(x_0\) has an open set on which \(R^{h_{x_0}}=\kappa R_0\). The tensor \(R^{h_{x_0}}-\kappa R_0\) is real analytic. The identity theorem extends its vanishing to the entire indicatrix. By \cite[Proposition~2.20]{LL} we have \(\kappa=1\), so the Hessian cone metric \(dr^2+r^2h_{x_0}\), with \(r=F_{x_0}(y)\), is flat.

The analytic Laugwitz theorem of Li--Liu now implies that \(F_{x_0}^2\) is quadratic \cite[Theorem 1.2]{LL}, contrary to the hypothesis. Hence \(B\equiv0\).
\end{proof}

\begin{remark}
Only the chosen tangent norm is assumed analytic in Theorem~\ref{thm:analytic}. The other fibres and all dependence on the base remain smooth. This result does not remove the fibrewise analyticity assumption from the Li--Liu theorem: analyticity is used on the one selected indicatrix to continue its curvature identity and then to apply analytic Laugwitz rigidity.
\end{remark}

\begin{corollary}
Assume \(n\ge4\). Either of the following conditions suffices for Berwaldness. One indicatrix has no open subset of constant sectional curvature, or the tangent norm is analytic on the whole slit fibre for a dense set of base points.
\end{corollary}
\begin{proof}
In the first case an indicatrix carrying \(B_x\ne0\) would give a patch of constant curvature on every indicatrix by Lemma~\ref{lem:isotropic} and parallel translation. In the second case consider the open set \(O=\{x:B_x\ne0\}\). If \(O\) is nonempty, Theorem~\ref{thm:analytic} makes every analytic fibre over \(O\) Euclidean. The Cartan cubic consequently vanishes over a dense subset of \(O\). Continuity gives \(D_y g=0\) over all of \(O\). Evaluating \(g\) on a smooth local nonzero section identifies \(F|_O\) with a Riemannian metric, contradicting \(B_x\ne0\) on \(O\).
\end{proof}

\subsection{Vanishing on a Euclidean tangent fibre}

\begin{lemma}[A Codazzi quartic on a manifold of positive Ricci curvature]\label{lem:diagonal-quartic}
Let \((S,h)\) be a closed Riemannian manifold of dimension \(m\ge2\) with positive Ricci curvature. Suppose \(Q\) is a smooth symmetric quartic with \(\nabla Q\) fully symmetric. If at each point \(Q=\sum_i\lambda_i(\theta^i)^{\otimes4}\) for some orthonormal coframe, then \(Q=0\).
\end{lemma}
\begin{proof}
If \(Q\ne0\), maximize \(|Q(v,v,v,v)|\) on the unit tangent bundle. Changing the sign of \(Q\) if needed, write \(L=Q_p(e,e,e,e)>0\) at a maximizing pair. In a diagonalizing frame,
\[
 \left|\sum_i\lambda_i v_i^4\right|\le\max_i|\lambda_i|\sum_i v_i^4\le\max_i|\lambda_i|.
\]
Equality at \(e\) makes it a coordinate axis. Extend \(e\) temporarily to a local field \(b\). The symmetric form \(Q(b,b,\cdot,\cdot)\) at \(p\) has the simple eigenvalue \(L\) on this axis and vanishes on its orthogonal complement. Its simple eigenline therefore has a smooth local unit section, again denoted by \(e\). At each nearby point the form is diagonal in any coframe decomposing \(Q\), so this section is an axis throughout its domain.

Put \(\lambda=Q(e,e,e,e)>0\) and \(D=e^\perp\). Every mixed component involving \(e\) and vectors in \(D\) vanishes. For local sections \(X,Y\) of \(D\), symmetry gives
\begin{align*}
 \lambda h(\nabla_Xe,Y)&=(\nabla_XQ)(Y,e,e,e)=(\nabla_eQ)(X,Y,e,e)=0,\\
 X\lambda&=(\nabla_XQ)(e,e,e,e)=(\nabla_eQ)(X,e,e,e)=\lambda h(\nabla_ee,X).
\end{align*}
Thus \(\nabla_Xe=0\) and \(A=\nabla_ee\) is the projection of \(\operatorname{grad}\log\lambda\) to \(D\). Since \(h([X,e],e)=h(X,A)\), we have \(R(X,e)e=\nabla_XA-h(X,A)A\). At \(p\), \(\lambda\) attains its maximum and \(d\lambda=0\), so \(h(R(X,e)e,X)=\operatorname{Hess}(\log\lambda)(X,X)\le0\). Taking the trace over \(D_p\) contradicts \(\Ric(e,e)>0\).
\end{proof}

\begin{proof}[Proof of Theorem~\ref{thm:euclidean-fibre}]
Choose coordinates in which \(F_{x_0}(u)=|u|\), and use nonlinear parallel translation \(P_t\) along a base curve with \(x(0)=x_0\) and \(\dot x(0)=a\). Put \(J_t=D_uP_t\). The Landsberg condition gives \(P_t^*g_{x(t)}=\delta\), so the target Hessian metric is flat. Write \(C_t=\tfrac12D_y g_{x(t)}\), raise its last index with \(g_{x(t)}\), and put \(T_t=P_t^*(C_t^\sharp)\). The Levi-Civita connection \(D_y+C_t^\sharp\) pulls back to \(D_u\), whereas \(P_t^*D_y=D_u+J_t^{-1}D_u^2P_t\). Thus \(T_t=-J_t^{-1}D_u^2P_t\). By the curvature formula for a Hessian metric \cite[\S2]{LL}, its flatness gives
\[
 [T_t(v,\cdot),T_t(w,\cdot)]=0.
\]
At \(t=0\), \(P_0=\Id\) and \(\dot P_0=-a^j\partial_{y^j}G(x_0,u)\). Hence \(T_0=0\) and \(\dot T_0(v,w)=B(x_0,u)(a,v,w)\).

Fix \(u\) and write \(Q\) for the fully symmetric quartic obtained by lowering the Berwald index with \(\delta\). Set \(\langle Q_{ab}v,w\rangle=Q(a,b,v,w)\). Dividing the commutator by \(t^2\) and passing to zero gives \([Q_{ab},Q_{ad}]=0\) for all \(a,b,d\). Polarization in \(a\) yields
\[
 K(a,b,c,d):=[Q_{ab},Q_{cd}]=[Q_{ad},Q_{cb}]=K(a,d,c,b).
\]
Consequently \(K\) is invariant under the transpositions \((12),(34),(24)\), which generate all permutations. Exchanging the two pairs also reverses the commutator, so \(K=0\). The commuting self-adjoint operators \(Q_{ab}\) preserve \(u^\perp\) by radial vanishing. In a common orthonormal eigenbasis of \(u^\perp\), \(Q(a,b,e_i,e_j)=0\) for \(i\ne j\). Full symmetry then gives the diagonal decomposition of Lemma~\ref{lem:diagonal-quartic}.

On the Euclidean unit sphere \(\Sigma_{x_0}\), the Cartan cubic vanishes. Equation~\eqref{eq:twisted} therefore makes \(\nabla Q\) fully symmetric there. Since \(n-1\ge2\), the sphere has positive Ricci curvature, and Lemma~\ref{lem:diagonal-quartic} gives \(Q=0\) on the sphere. Radial vanishing and homogeneity yield \(B(x_0,u)=0\) for all \(u\ne0\).
\end{proof}

\section{The zero-curvature branch}

The preceding methods give sharp restrictions when the spray curvature produces many linear symmetries. They do not settle the case in which all these curvature endomorphisms vanish. We record the local equations in a flat gauge to make the remaining problem explicit.

Suppose the nonlinear connection is flat on a coordinate ball centred at \(x_0\). Parallel translation gives homogeneous fibre diffeomorphisms \(P_x:T_{x_0}M\setminus0\to T_xM\setminus0\), with \(P_{x_0}(u)=u\). Compactness of the reference indicatrix lets us shrink the ball uniformly in the initial direction. Put \(J=D_uP_x\), \(E_0=F_{x_0}^2/2\), and \(E_x=E_0\circ P_x^{-1}\). Hessian-isometric parallel translation and torsion-freeness give
\begin{align}
 dE_0(u)\big[J^{-1}D_u^2P_x(\xi,\eta)\big]&=0,\label{eq:flatiso}\\
 (\partial_{x^i}J)^\alpha{}_\beta(J^{-1})^\beta{}_j
 &=(\partial_{x^j}J)^\alpha{}_\beta(J^{-1})^\beta{}_i.\label{eq:flattorsion}
\end{align}
The first equation follows by twice differentiating \(E_x(P_x(u))=E_0(u)\). The second follows by differentiating the identity \(N_i(x,P_x(u))=-\partial_{x^i}P_x(u)\).

Conversely, let \(E_0\) be the energy of a smooth strongly convex Minkowski norm and suppose the normalized homogeneous fibre diffeomorphisms \(P_x\) satisfy \eqref{eq:flatiso} and \eqref{eq:flattorsion}. The first equation gives \(P_x^*D^2E_x=D^2E_0\), hence strong convexity of \(E_x\). The coefficients \(N_i\) define a flat conservative connection, and the second equation gives \(\partial_{y^j}N_i^\alpha=\partial_{y^i}N_j^\alpha\). With \(G^\alpha=y^iN_i^\alpha/2\), homogeneity yields \(\partial_{y^i}G^\alpha=N_i^\alpha\). Differentiating \(\partial_{x^j}E_x=N_j^\alpha\partial_{y^\alpha}E_x\) in \(y^i\) and contracting with \(y^j\) gives
\[
 y^j\partial_{x^j}\partial_{y^i}E_x-\partial_{x^i}E_x
     =2(g_y)_{i\alpha}G^\alpha .
\]
This identifies \(G\) with the canonical spray of \(E_x\). The metric is Landsberg because its parallel translations preserve the Hessian metric. It is Berwald precisely when the normalized maps \(P_x\) are linear in \(u\). Thus the flat branch is a nonlinear system of Hessian-isometry and integrability equations.

At the Euclidean reference energy \(E_0(u)=|u|^2/2\), Theorem~\ref{thm:euclidean-fibre} imposes a restriction on the solutions of the linearized equations that extend to exact solutions. Use coordinates centred at \(x_0=0\). Let \(\Phi\) be smooth and positively homogeneous of degree three on \(\R^n\setminus0\), and put
\[
 V^\alpha_x(u)=x^i\partial_i\partial_\alpha\Phi(u),
\]
where the derivatives are in \(u\). The variation \(P_x(u)=u+tV_x(u)\) satisfies both equations to first order in \(t\). Indeed, \(u^\alpha\partial_{\alpha ijk}\Phi=0\) by Euler's identity for the degree-zero third derivatives, and \(\partial_{ij\alpha}\Phi\) is symmetric in \(i,j\).

Suppose \(n\ge3\) and this variation is the derivative at \(t=0\) of a smooth family of exact solutions \(P_{t,x}\) with the same Euclidean reference energy, \(P_{0,x}=\Id\) and \(P_{t,0}=\Id\). For each \(t\), Theorem~\ref{thm:euclidean-fibre} gives \(B_t(0,u)=0\). The relation \(N_{t,i}(0,u)=-\partial_{x^i}P_{t,x}(u)|_{x=0}\) yields
\[
 0=\left.\partial_t B_t^\alpha{}_{ijk}(0,u)\right|_{t=0}
   =-\partial_{\alpha ijk}\Phi(u).
\]
Thus \(D^4\Phi=0\) on the connected slit fibre. Its third derivative is constant, and homogeneity makes \(\Phi\) a cubic polynomial. Conversely, suppose that \(\Phi\) is a homogeneous cubic polynomial, and put
\[
 A^\alpha{}_{ij}=\partial_{\alpha ij}\Phi,\qquad
 A(x,u)^\alpha=A^\alpha{}_{ij}x^iu^j.
\]
Define
\[
 f_t(x)=x-\frac{t}{2}A(x,x),\qquad
 E_{t,x}(y)=\frac12|Df_t(x)y|^2.
\]
On a sufficiently small neighbourhood of \(x=0\) and for small \(t\), \(f_t\) is a local diffeomorphism. The energy \(E_{t,x}\) is that of the flat Riemannian metric \(f_t^*\delta\), where \(\delta\) denotes the Euclidean metric. Its parallel translation from \(0\) to \(x\) is
\[
 P_{t,x}(u)=(Df_t(x))^{-1}Df_t(0)u
          =(\Id-tA(x,\cdot))^{-1}u.
\]
This family satisfies \(P_{0,x}=P_{t,0}=\Id\) and the exact equations \eqref{eq:flatiso}--\eqref{eq:flattorsion}. Moreover,
\[
 \left.\partial_tP_{t,x}^\alpha(u)\right|_{t=0}
 =A(x,u)^\alpha=x^i\partial_{i\alpha}\Phi(u)=V_x^\alpha(u).
\]
Thus, within the displayed potential family, a variation extends to a smooth exact solution if and only if \(\Phi\) is a cubic polynomial. The example \(\Phi(u)=u_1^4/|u|\) cannot extend to such a family. For a general smooth reference energy, whether every solution of \eqref{eq:flatiso}--\eqref{eq:flattorsion} on the entire slit fibres is linear in \(u\) in dimension \(n\ge4\) remains open in this argument.

\medskip
\noindent\textbf{Acknowledgments:} This study was funded by the National Key R \& D Program of China (Grant No. 2024YFA1013203) and the Science and Technology Research Program of Chongqing Municipal Education Commission (Grant No. KJZD-K202301110). The authors used ChatGPT 6 Astra to draft and revise text, to develop and check proofs, and to compare the paper's statements about the cited literature with the sources. The authors reviewed and verified all such output and take full responsibility for the content of this paper.

\end{document}